\documentclass[10pt]{amsart}
\usepackage[paperwidth=192mm,paperheight=270mm,textwidth=144mm,
  textheight=608pt,headheight=7pt,headsep=26pt,footskip=18pt,
  hcentering,top=20mm]{geometry}
\usepackage{amsmath,amssymb,mathtools}
\usepackage{microtype,needspace}
\usepackage[colorlinks=true,linkcolor=blue,citecolor=blue,urlcolor=blue]{hyperref}
\usepackage{orcidlink}
\hypersetup{pdftitle={Canonical and Brauer character degrees relative to normal subgroups},
 pdfauthor={Kaveh Dastouri},pdfsubject={Relative character degrees and the derived length of normal subgroups}}

\newtheorem{theorem}{Theorem}[section]
\newtheorem{proposition}[theorem]{Proposition}
\newtheorem{lemma}[theorem]{Lemma}
\newtheorem{corollary}[theorem]{Corollary}
\newtheorem{conjecture}[theorem]{Conjecture}
\newtheorem*{theorema}{Theorem A}
\newtheorem*{theoremb}{Theorem B}
\newtheorem*{theoremc}{Theorem C}
\theoremstyle{remark}
\newtheorem{example}[theorem]{Example}
\newtheorem*{introexample}{Example}

\DeclareMathOperator{\Irr}{Irr}
\DeclareMathOperator{\IBr}{IBr}
\DeclareMathOperator{\cd}{cd}
\DeclareMathOperator{\dl}{dl}
\DeclareMathOperator{\Syl}{Syl}
\DeclareMathOperator{\SL}{SL}
\DeclareMathOperator{\core}{core}
\newcommand{\F}{\mathbf F}
\newcommand{\OO}{\mathbf O}

\newcommand{\Pp}[1]{\mathcal P_p(G\mid #1)}
\newcommand{\E}[1]{\mathcal E_\pi(G\mid #1)}
\newcommand{\Eodd}[1]{\mathcal E_{2'}(G\mid #1)}

\title[Relative canonical and Brauer character degrees]
{Canonical and Brauer character degrees relative to normal subgroups}
\author[Kaveh Dastouri]{Kaveh Dastouri\,\orcidlink{0000-0001-8075-5515}}
\address{Beijing International Center for Mathematical Research,
Peking University, Beijing, 100871, China}
\email{k.dastouri@bicmr.pku.edu.cn}
\date{}
\begin{document}
\begin{abstract}
Isaacs and Knutson asked whether $\dl(N)\le|\cd(G\mid N)|$ for
every solvable normal subgroup $N$ of a finite group $G$. This is a
relative version of the Taketa problem. We prove the inequality when
$G$ is solvable and $N$ has odd order. For $\pi$-separable $G$ and a
solvable normal $\pi$-subgroup $N$, we conjecture that $\dl(N)$ is at
most the number of distinct $\pi$-parts of degrees in $B_\pi(G\mid N)$.
We prove this bound when a Hall $\pi$-subgroup of $G$ has odd order,
in particular for every $\pi$ when $G$ has odd order. We also prove it
under monomiality hypotheses and when $N$ is nilpotent or has an
abelian normal $p$-complement. The same number bounds the Fitting
height of $N$. A bound involving the nilpotent residual gives the
conjecture for abelian-by-nilpotent $N$. For arbitrary finite $G$
and a normal $p'$-subgroup $N$, we relate divisibility of degrees in
$\IBr_p(G\mid N)$ to the structure of $N$. The number of distinct
$p'$-parts of these degrees bounds $\dl(N)$ when $N$ is nilpotent or
has an abelian normal $q$-complement for some prime $q\ne p$.
\end{abstract}
\maketitle

\section{Introduction}

All groups in this paper are finite. Write $\Irr(G)$ for the set of
irreducible complex characters of $G$, and put
$\cd(G)=\{\chi(1):\chi\in\Irr(G)\}$. We write $\dl(G)$ for the derived
length of a solvable group, with $\dl(1)=0$.
Taketa proved that monomial groups are solvable \cite{Taketa}.
His argument gives the Taketa inequality $\dl(G)\le|\cd(G)|$ for
these groups \cite[Theorem~5.12]{Isaacs76}. The Isaacs--Seitz conjecture,
also known as the Taketa problem, asserts that this inequality holds
for every solvable group. Isaacs stated the conjecture in the opening
paragraph of \cite{Isaacs75} and attributed it to G.~Seitz in
\cite[p.~206, following Theorem~12.15]{Isaacs76}.

Isaacs proved the bound $3|\cd(G)|-2$ for solvable groups
\cite[Corollary~7]{Isaacs75}, and Berger proved the conjecture for
groups of odd order \cite{Berger}. Gluck obtained the bound
$2|\cd(G)|$ \cite{Gluck}. Kildetoft improved it to $2|\cd(G)|-3$
when $|\cd(G)|\ge3$ \cite{Kildetoft12}. Keller's work on orbit sizes
gives bounds for $\dl(G/\F(G))$ \cite{Keller1,Keller2,Keller3,KellerSurvey}.
Combined with the nilpotent relative bound of Isaacs and Knutson
\cite[Corollary~3.3]{IK}, it gives
$\dl(G)\le|\cd(G)|+O(\log|\cd(G)|)$.
Moret\'o studied bounds involving the prime parts of character degrees
\cite{Moreto}.

The conjecture holds for solvable groups with at most five character
degrees. The two- and three-degree cases were proved by Isaacs and
Passman \cite{IsaacsPassman} and Isaacs \cite{Isaacs69}, respectively.
See also \cite[Corollary~12.6 and Theorem~12.15]{Isaacs76}.
Garrison proved the four-degree case \cite{Garrison}, and Lewis
proved the five-degree case \cite{Lewis1,Lewis2}.
Other sufficient conditions use degree graphs, prescribed degrees,
or induction \cite{Azizi11,AziziLewis,Kildetoft17,LewisGraph}.
\c C{\i}narc{\i} and Erko\c c proved the conjecture when distinct
nonlinear monolithic characters with the same kernel have distinct
degrees \cite{CinarciErkoc}.

Isaacs and Knutson introduced the relative problem in \cite{IK}.
For $N\unlhd G$, they defined
\[
 \begin{aligned}
 \Irr(G\mid N)&=\{\chi\in\Irr(G):N\nleq\ker\chi\},\\
 \cd(G\mid N)&=\{\chi(1):\chi\in\Irr(G\mid N)\}.
 \end{aligned}
\]
They asked in \cite[p.~304]{IK} whether
\begin{equation}\label{eq:relative}
 \dl(N)\le|\cd(G\mid N)|
\end{equation}
for every solvable normal subgroup $N$ of an arbitrary group $G$.
Taking $N=G$ gives the ordinary conjecture. Indeed, a nontrivial
solvable group has a nonprincipal linear character, so
$\cd(G\mid G)=\cd(G)$. One can also take $N=G'$, since
\[
 \cd(G\mid G')=\cd(G)\setminus\{1\},
 \qquad \dl(G)=1+\dl(G')
\]
for nontrivial solvable $G$.

Isaacs and Knutson proved \eqref{eq:relative} for nilpotent $N$
in \cite[Corollary~3.3]{IK}. Their Theorem~B treats at most two
relative degrees, and their Theorem~C treats three relative degrees
when $G$ is $p$-solvable for every prime divisor $p$ of $|N|$.
They also proved a quadratic bound in general and a linear bound for
solvable $G$ \cite[Theorem~A]{IK}, as well as the bound
$h(N)\le|\cd(G\mid N)|$ for the Fitting height
\cite[Corollary~4.4]{IK}.
The relative inequality holds when $G$ is monomial
\cite[Theorem~1]{Azizi13}, when $N$ is a normal Hall subgroup
satisfying $\dl(N)\le|\cd(N)|$ \cite{Robati20}, or when $N$ has
an abelian normal $p$-complement \cite[Theorem~2.5]{YEG13}.

We study a refinement of \eqref{eq:relative} using Isaacs's canonical
characters. Let $\pi$ be a set of primes, and let $\pi'$ be its
complement. A group is $\pi$-separable if it has a normal series
whose factors are $\pi$-groups or $\pi'$-groups.
For such a group, Isaacs constructed a canonical set
$B_\pi(G)\subseteq\Irr(G)$ and the set $I_\pi(G)$ of irreducible
$\pi$-partial characters \cite{Isaacs84}.
Restriction to the $\pi$-elements gives a degree-preserving bijection
from $B_\pi(G)$ onto $I_\pi(G)$. These characters are discussed in
\cite{Isaacs94} and in Chapters~3--5 of \cite{Isaacs18}.
Chapter~5 of the latter book proves the canonical lifting theorem.

For a positive integer $d$, let $d_\pi$ be its $\pi$-part.
For $N\unlhd G$, put
\[
 \begin{aligned}
 B_\pi(G\mid N)&=B_\pi(G)\cap\Irr(G\mid N),\\
 \E{N}&=\{\chi(1)_\pi:\chi\in B_\pi(G\mid N)\}.
 \end{aligned}
\]
We also write $\cd(G\mid N)_\pi=\{d_\pi:d\in\cd(G\mid N)\}$.
The number of members of $\E{N}$ counts distinct $\pi$-parts,
so several canonical degrees may contribute the same value.

\begin{samepage}
\begin{conjecture}\label{conj:canonical}
Let $G$ be $\pi$-separable, and let $N\unlhd G$ be a solvable
$\pi$-subgroup. Then
\[
 \dl(N)\le|\E{N}|\le|\cd(G\mid N)_\pi|\le|\cd(G\mid N)|.
\]
\end{conjecture}
\end{samepage}

The last two inequalities follow from $B_\pi(G)\subseteq\Irr(G)$
and the map $d\mapsto d_\pi$. If $\pi$ contains every prime divisor
of $|G|$, then $B_\pi(G)=\Irr(G)$ and $\E{N}=\cd(G\mid N)$.
Thus Conjecture~\ref{conj:canonical} contains the relative and ordinary
conjectures. Solvability of $N$ is needed, since every finite group
is $\pi$-separable when $\pi$ is the set of all primes.
If $G$ is $p$-solvable and $\pi=p'$, the Fong--Swan theorem shows
that $I_{p'}(G)$ is the set $\IBr_p(G)$ of irreducible $p$-Brauer
characters of $G$ \cite[p.~72]{Isaacs18}. The next example shows
that the last two inequalities in Conjecture~\ref{conj:canonical}
can be strict simultaneously.
\begin{introexample}
Take $G=D_8\times S_4$, $N=D_8\times1$ and $\pi=\{2\}$, where $D_8$
is dihedral of order eight. Since $|G|=2^6\cdot3$,
its $\pi$-elements are precisely its $3$-regular elements.
The $3$-Brauer degrees of $S_4$ are
$1,1,3,3$. Indeed, $S_4/V\cong S_3$ contributes two linear
characters, where $V$ is the normal Klein four-subgroup. The three nonprincipal
characters of $V$ form one orbit, and a representative has two
linear extensions to its inertia group $V\rtimes C_2$.
The nonprincipal characters of $D_8$ have degrees one and two.
Thus direct products and $\cd(S_4)=\{1,2,3\}$ give
\[
 \E{N}=\{1,2\},\quad
 \cd(G\mid N)_\pi=\{1,2,4\},\quad
 \cd(G\mid N)=\{1,2,3,4,6\}.
\]
Thus the chain in Conjecture~\ref{conj:canonical} reads
$2\le2<3<5$.
\end{introexample}

The conjecture would also bound the derived length of an
arbitrary solvable normal subgroup $N$ of $G$.
Choose a shortest series $1=N_0<\cdots<N_t=N$ of subgroups normal
in $G$ for which each factor $N_i/N_{i-1}$ is a $\sigma_i$-group,
where $\sigma_i\in\{\pi,\pi'\}$. Such a series exists since $G$ is
$\pi$-separable. Applying the conjecture to each
factor in $G/N_{i-1}$ would give
\begin{equation}\label{eq:series}
 \dl(N)\le\sum_{i=1}^{t}\dl(N_i/N_{i-1})
 \le\sum_{i=1}^{t}
   |\mathcal E_{\sigma_i}(G/N_{i-1}\mid N_i/N_{i-1})|.
\end{equation}

Our first theorem includes the odd-order case and two conditions
involving induction. Recall that a character is monomial if it is
induced from a linear character. An irreducible ordinary or
$\pi$-partial character $\varphi$ is \emph{pseudo-monomial} if the
degrees of all its irreducible inducers have greatest common divisor
one. Here an inducer is a pair $(U,\psi)$ of the same character type
with $\psi^G=\varphi$, and $(G,\varphi)$ is allowed.
A \emph{pseudo-$M$-group} has every irreducible ordinary character
pseudo-monomial. A \emph{pseudo-$M_\pi$-group} has the corresponding
property for its irreducible $\pi$-partial characters.
These notions come from Isaacs \cite{IsaacsTaketa}, Gunter
\cite{Gunter}, and Chen and Lewis \cite{ChenLewis}.
Monomial $\pi$-partial characters and derived length were studied
in \cite{DIG}.

\begin{samepage}
\begin{theorema}
Let $G$ be $\pi$-separable, let $H$ be a Hall $\pi$-subgroup of $G$,
and let $N\unlhd G$ be a $\pi$-subgroup. Suppose that $H$ has odd
order, that $H$ is a pseudo-$M$-group, or that $G$ is a
pseudo-$M_\pi$-group. Then $N$ is solvable and
\[
 \dl(N)\le|\E{N}|.
\]
\end{theorema}
\end{samepage}

\begin{samepage}
\begin{corollary}\label{cor:odd}
\leavevmode
\begin{enumerate}
\item If $G$ has odd order, $\pi$ is any set of primes, and
$N\unlhd G$ is a $\pi$-subgroup, then
\[
 \dl(N)\le|\E{N}|\le|\cd(G\mid N)_\pi|\le|\cd(G\mid N)|.
\]
\item If $G$ is solvable and $N\unlhd G$ has odd order, then
\[
 \dl(N)\le|\Eodd{N}|\le|\cd(G\mid N)_{2'}|\le|\cd(G\mid N)|.
\]
\end{enumerate}
\end{corollary}
\end{samepage}
\begin{proof}
In (1), $G$ is solvable by the Feit--Thompson theorem.
It is therefore $\pi$-separable, and every Hall $\pi$-subgroup has
odd order. In (2), take $\pi=2'$, the set of odd primes.
Theorem~A gives the first inequality in each case.
The other inequalities follow from the definitions.
\end{proof}

Part~(1) proves \eqref{eq:series} for groups of odd order.
Part~(2) extends Berger's theorem to normal subgroups of odd order
in solvable groups. For $\pi=2'$, solvability is equivalent to
$\pi$-separability, since both odd-order groups and $2$-groups are
solvable. The members of $\Eodd{N}$ are precisely the odd parts of
the degrees of the irreducible $2$-Brauer characters whose kernels
do not contain $N$.

We next treat nilpotent normal subgroups and normal subgroups with
an abelian normal $p$-complement.

\begin{samepage}
\begin{theoremb}
Let $G$ be $\pi$-separable and let $N\unlhd G$ be a $\pi$-subgroup.
\begin{enumerate}
\item If $N$ has an abelian normal $p$-complement for some $p\in\pi$, then
\[
 \dl(N)\le|\{\chi(1)_p:\chi\in B_\pi(G\mid N)\}|\le|\E{N}|.
\]
\item If $N$ is nilpotent, then $\dl(N)\le|\E{N}|$.
\end{enumerate}
\end{theoremb}
\end{samepage}

If $p\notin\pi$, the normal $p$-complement of a $\pi$-group $N$
is $N$ itself. In that case the abelian normal complement hypothesis
simply says that $N$ is abelian.

Write $\F(N)$ for the Fitting subgroup and $h(N)$ for the Fitting
height of a solvable group, with $h(1)=0$.
The \emph{nilpotent residual} $N^\infty$ is the smallest normal
subgroup with nilpotent quotient. It is the stable term of the
lower central series. Thus $N^\infty\le N'$ and $N^\infty=1$
exactly when $N$ is nilpotent. A group is \emph{abelian-by-nilpotent}
if it has an abelian normal subgroup with nilpotent quotient.
Equivalently, its nilpotent residual is abelian.

\begin{samepage}
\begin{theoremc}
Let $G$ be $\pi$-separable, and let $N\unlhd G$ be a solvable
$\pi$-subgroup. Then
\[
 h(N)\le|\E{N}|,\qquad
 \dl(N)\le|\E{N}|+\max\{\dl(N^\infty)-1,0\}.
\]
In particular, Conjecture~\ref{conj:canonical} holds if $N$ is
abelian-by-nilpotent or if every Sylow subgroup of $N$ is abelian.
\end{theoremc}
\end{samepage}

Taking all primes in Theorem~C proves the ordinary relative bound
for abelian-by-nilpotent $N$ in any finite group $G$.
Applying this to $N=G'$ gives the ordinary Isaacs--Seitz inequality
when $G'$ is abelian-by-nilpotent.
We also obtain the general bound
$\dl(N)\le3|\E{N}|-2$ when $N\ne1$ and a Hall $\pi$-subgroup
of $G$ is solvable (Corollary~\ref{cor:linear}).

The proofs use the least and largest canonical parts in different
ways. Fong characters identify the least member of $\E{N}$ with
the least degree in $\Irr(H\mid N)$ for a Hall $\pi$-subgroup $H$.
This lets us apply ordinary kernel theorems inside $H$.
For the largest part, we prove a canonical version of the kernel
theorem of Isaacs and Knutson \cite[Theorem~4.1]{IK}.
It shows that passing to $N/\F(N)$ removes the largest value from
the relative canonical set.

Let $p$ be a prime and $N\unlhd G$ a $p'$-subgroup. For an
irreducible $p$-Brauer character $\varphi$, its kernel is the kernel
of a representation affording it. Put
\[
 \begin{aligned}
 \IBr_p(G\mid N)&=\{\varphi\in\IBr_p(G):N\nleq\ker\varphi\},\\
 e_p(G\mid N)&=
   \bigl|\{\varphi(1)_{p'}:\varphi\in\IBr_p(G\mid N)\}\bigr|.
 \end{aligned}
\]
If $G$ is $p$-solvable, then $I_{p'}(G)=\IBr_p(G)$, as noted
above, and Isaacs's canonical lifts give
\[
 e_p(G\mid N)=|\mathcal E_{p'}(G\mid N)|.
\]
Indeed, the lift and its Brauer character have the same restriction
to $N$. Thus each of the canonical results above has a Brauer
specialization with $\pi=p'$, under its stated hypotheses.

Wang considered a Hall $p'$-subgroup $H$ of a solvable group $G$.
Writing $t$ for the number of distinct degrees in $\IBr_p(G)$, he
proved $\dl(H)\le3t-2$, and $\dl(H)\le t$ when $G$ has odd order
\cite[Corollary]{Wang}. For a normal $p'$-subgroup the relative
quantity $e_p(G\mid N)$ is defined for every finite group $G$.
This leads to the following conjecture.

\begin{samepage}
\begin{conjecture}\label{conj:brauer}
Let $G$ be a finite group, let $p$ be a prime, and let $N$ be a
solvable normal $p'$-subgroup of $G$. Then $\dl(N)\le e_p(G\mid N)$.
\end{conjecture}
\end{samepage}

In Section~\ref{sec:brauer} we prove that, for every nontrivial
normal $p'$-subgroup $N$, the relative ordinary and $p$-Brauer
degrees have the same greatest common divisor. Moreover, every
relative Brauer degree over $N$ is divisible by $p$ exactly when
$C_N(P)=1$ for $P\in\Syl_p(G)$
(Theorem~\ref{thm:brauer-thompson}). For $q\ne p$, divisibility
of all the degrees over $N'$ by $q$ gives a normal $q$-complement
in $N$. If none of the degrees over $N$ is divisible by $q$, then
$N$ has a normal abelian Sylow $q$-subgroup
(Proposition~\ref{prop:brauer-ito}).
Theorem~\ref{thm:brauer-taketa} proves Conjecture~\ref{conj:brauer}
when $N$ is nilpotent or has an abelian normal $q$-complement.
It also shows that $e_p(G\mid N)\le1$ forces $N$ to be abelian.

\section{Canonical characters and least degrees}\label{sec:canonical}

Throughout this section, $G$ is $\pi$-separable. Write $G_\pi$ for
the set of elements of $G$ whose orders are $\pi$-numbers, and put
$\chi^0=\chi|_{G_\pi}$ for an ordinary character $\chi$. Such
restrictions are the $\pi$-partial characters of $G$. A nonzero
$\pi$-partial character is irreducible if it cannot be written as
a sum of two nonzero $\pi$-partial characters. Each member of
$I_\pi(G)$ has an ordinary irreducible lift, and it may have more
than one. Isaacs's set $B_\pi(G)$ selects one lift of each.

For $\theta\in\Irr(S)$, its \emph{determinantal order} $o(\theta)$
is the order of the linear character given by the determinant of
a representation affording $\theta$. A character $\chi\in\Irr(G)$
is \emph{$\pi$-special} if $\chi(1)$ is a $\pi$-number and
$o(\theta)$ is a $\pi$-number for every constituent $\theta$ of
$\chi_S$, for every subnormal subgroup $S$ of $G$. It is
\emph{$\pi$-factored} if it is the product of a $\pi$-special and
a $\pi'$-special character. Using subnormal pairs with
$\pi$-factored characters, Isaacs assigns to $\chi$ a nucleus
$(W,\gamma)$, unique up to $G$-conjugacy, with $W\le G$,
$\gamma\in\Irr(W)$ and $\gamma^G=\chi$. His construction is
given in \cite[Chapter~4]{Isaacs18}. The set $B_\pi(G)$ consists
of those $\chi$ for which $\gamma$ is $\pi$-special. By
\cite[Theorem~5.1]{Isaacs18}, the map
\[
 B_\pi(G)\longrightarrow I_\pi(G),\qquad \chi\longmapsto\chi^0,
\]
is a degree-preserving bijection.

If $K\unlhd G$, identify the characters of $G/K$ with their
inflations to $G$. By Lewis \cite[Theorem~1.1]{LewisQuotients},
$B_\pi(G/K)=B_\pi(G)\cap\Irr(G/K)$. In particular,
\begin{equation}\label{eq:canonical-inflation}
 \mathcal E_\pi(G/K\mid NK/K)\subseteq\E{N}.
\end{equation}

Let $H$ be a Hall $\pi$-subgroup of $G$. A \emph{Fong character}
of $\varphi\in I_\pi(G)$ is a constituent of least degree of the
ordinary character $\varphi_H$. Isaacs studied these characters
in \cite{Isaacs86}. By \cite[Theorem~3.4]{Isaacs18}, each such
constituent $\alpha$ satisfies
\[
 \alpha(1)=\varphi(1)_\pi,\qquad [\varphi_H,\alpha]=1,\qquad
 [\mu_H,\alpha]=0\quad(\mu\in I_\pi(G),\ \mu\ne\varphi).
\]
Thus $\mathcal E_\pi(G)=\{\chi(1)_\pi:\chi\in B_\pi(G)\}$ is the
set of degrees of all Fong characters of $H$. For $N\unlhd G$ a
$\pi$-subgroup, $\E{N}$ retains the degrees of the Fong characters
associated with $\chi\in B_\pi(G\mid N)$.
Isaacs proved that $\bigcap_{\chi\in B_\pi(G)}\ker\chi
=\OO_{\pi'}(G)$ \cite[Corollary~4.22]{Isaacs18}. Hence if a
subgroup $S$ is not a $\pi'$-group, there is some $\chi\in B_\pi(G)$
with $S\nleq\ker\chi$. In particular, $\E{N}$ is nonempty for
every nontrivial normal $\pi$-subgroup $N$.

\Needspace{13\baselineskip}
\begin{lemma}\label{lem:relative-fong}
Let $G$ be $\pi$-separable.
\begin{enumerate}
\renewcommand{\labelenumi}{\textup{(\roman{enumi})}}
\item Let $S\unlhd G$ and $S\le U\le G$. If $\alpha\in\Irr(U)$ is a
constituent of $\chi_U$ for $\chi\in\Irr(G)$, then
$S\le\ker\alpha$ if and only if $S\le\ker\chi$.
\item Let $1\ne S\unlhd G$ be a $\pi$-subgroup and let $H$ be a
Hall $\pi$-subgroup of $G$. For each $\beta\in\Irr(H\mid S)$,
\[
 \beta(1)=\sum_{\chi\in B_\pi(G\mid S)}
                 [\chi_H,\beta]\,\chi(1)_\pi .
\]
\item Under the hypotheses of \textup{(ii)},
$\min\cd(H\mid S)=\min\E{S}$. Each $\beta\in\Irr(H\mid S)$ of
this degree is a Fong character of a unique
$\chi\in B_\pi(G\mid S)$, and $[\chi_H,\beta]=1$.
\end{enumerate}
\end{lemma}
\begin{proof}
For (i), the restriction $\alpha_S$ is a part of $\chi_S$.
If $S\le\ker\alpha$, then $1_S$ occurs in $\chi_S$. Clifford's
theorem shows that all constituents of $\chi_S$ are principal.
The reverse implication follows by restriction.

For (ii), Isaacs's formula \cite[Theorem~4.27]{Isaacs18} gives the
displayed sum over all $\chi\in B_\pi(G)$. By (i), each nonzero
term belongs to a character in $B_\pi(G\mid S)$.

Put $a=\min\E{S}$. By (ii), every $\beta\in\Irr(H\mid S)$ has
degree at least $a$. Choose $\chi\in B_\pi(G\mid S)$ with
$\chi(1)_\pi=a$. A Fong constituent of $\chi_H$ has degree $a$
and belongs to $\Irr(H\mid S)$ by (i). This gives equality of the
minima. If $\beta(1)=a$, the sum in (ii) has a single nonzero term
and its multiplicity is one. Thus $\beta(1)=\chi(1)_\pi$ for the
unique $\chi$ in that term, so $\beta$ is its Fong character.
\end{proof}

We first use the minimum identity for Hall subgroups of odd order
and for pseudo-monomial characters.
For $\alpha\in\Irr(H)$, put
\[
 D_H^{\rm ind}(\alpha)=
 \{\eta(1):U\le H,\ \eta\in\Irr(U),\ \eta^H=\alpha\}.
\]
The character $\alpha$ is pseudo-monomial if
$\gcd D_H^{\rm ind}(\alpha)=1$.
The pair $(H,\alpha)$ is included, so this is a nonempty finite set.
Isaacs proved that pseudo-$M$-groups are solvable
\cite{IsaacsTaketa}.

\begin{samepage}
\begin{lemma}\label{lem:pseudo-ordinary}
Let $1\ne S\unlhd H$, and let $\alpha\in\Irr(H\mid S)$
have least possible degree. If $\alpha$ is pseudo-monomial, then
$S'\le\ker\alpha$.
\end{lemma}
\end{samepage}
\begin{proof}
Fix $\theta\in\Irr(S)$ under $\alpha$, and take any inducing pair
$\eta\in\Irr(U)$ with $\eta^H=\alpha$.
We claim that $S\le U$. This is immediate if $U=H$.
Otherwise $(1_U)^H$ contains $1_H$ and has degree
$[H:U]\le\alpha(1)$, so all its constituents have degree less
than $\alpha(1)$. By the minimality of $\alpha(1)$, each such constituent
has kernel containing $S$. Hence
$S\le\ker(1_U)^H\le U$.

Since $S\le U$ and $S\unlhd H$, Mackey's formula gives
\[
 \alpha_S=(\eta^H)_S
   =\sum_{x\in U\backslash H}(\eta^x)_S.
\]
The summand corresponding to $x=1$ is $\eta_S$.
By Clifford's theorem, every irreducible constituent of $\alpha_S$
is $H$-conjugate to $\theta$, and thus has degree $\theta(1)$.
Writing $\eta_S=\sum_{\tau\in\Irr(S)}m_\tau\tau$, we obtain
\[
 \eta(1)=\theta(1)\sum_{\tau\in\Irr(S)}m_\tau.
\]
Thus $\theta(1)$ divides $\eta(1)$ for every irreducible inducer.
It divides $\gcd D_H^{\rm ind}(\alpha)=1$, so $\theta(1)=1$.
All constituents of $\alpha_S$ are therefore linear, and
$S'\le\ker\alpha$.
\end{proof}

\begin{samepage}
\begin{proposition}\label{prop:hall-drop}
Suppose that a Hall $\pi$-subgroup $H$ of $G$ has odd order or is
a pseudo-$M$-group. For every nontrivial normal $\pi$-subgroup $S$,
\[
 \E{S'}\subseteq\E{S}\setminus\{\min\E{S}\}.
\]
\end{proposition}
\end{samepage}
\begin{proof}
By Lemma~\ref{lem:relative-fong}(iii), $a=\min\E{S}=\min\cd(H\mid S)$.
Let $\chi\in B_\pi(G\mid S)$ satisfy
$\chi(1)_\pi=a$, and choose a Fong constituent $\alpha$ of
$\chi_H$ of degree $a$.
By Lemma~\ref{lem:relative-fong}(i), $S\nleq\ker\alpha$.
If $H$ has odd order, every $\beta\in\Irr(H)$ of degree less than
$a$ has $S\le\ker\beta$. Berger's theorem
\cite[Theorem~2.2]{Berger} then gives $S'\le\ker\alpha$.
If $H$ is a pseudo-$M$-group, the same conclusion follows from
Lemma~\ref{lem:pseudo-ordinary}.
Lemma~\ref{lem:relative-fong}(i) now gives $S'\le\ker\chi$.
This holds for every $\chi$ with $\chi(1)_\pi=a$. Thus $a\notin\E{S'}$.
\end{proof}

We next work directly with partial inducers. For $\varphi\in I_\pi(G)$,
define
\[
 D_\pi^{\rm ind}(\varphi)=
 \{\psi(1):U\le G,\ \psi\in I_\pi(U),\ \psi^G=\varphi\}.
\]
As in \cite{ChenLewis}, $\varphi$ is pseudo-monomial if
$\gcd D_\pi^{\rm ind}(\varphi)=1$.
The next lemma is the $\pi$-partial-character analogue of
Lemma~\ref{lem:pseudo-ordinary}. Its hypothesis uses the least
$\pi$-part of a canonical relative degree.

\begin{samepage}
\begin{lemma}\label{lem:inducers}
Let $1\ne S\unlhd G$ be a $\pi$-subgroup, and choose
$\chi\in B_\pi(G\mid S)$ with
$a=\chi(1)_\pi=\min\E{S}$.
Put $\varphi=\chi^0$. Then every partial inducing subgroup for
$\varphi$ contains $S$. If $\theta\in\Irr(S)$ lies under $\chi$,
then
\[
 \theta(1)\mid\gcd D_\pi^{\rm ind}(\varphi).
\]
In particular, pseudo-monomiality of $\varphi$ gives $S'\le\ker\chi$.
\end{lemma}
\end{samepage}
\begin{proof}
Take $\psi\in I_\pi(U)$ with $\psi^G=\varphi$.
Choose a Hall $\pi$-subgroup $P$ of $U$, and a Hall $\pi$-subgroup
$H$ of $G$ containing $P$. Such a choice is possible because $G$
is $\pi$-separable. Then $S\le H$ and
\[
 [H:P]=[G:U]_\pi\le[G:U]_\pi\psi(1)_\pi
 =\varphi(1)_\pi=a.
\]
By Lemma~\ref{lem:relative-fong}(iii), $S\le\ker\beta$ for every
$\beta\in\Irr(H)$ with $\beta(1)<a$.
If $P<H$, all constituents of $(1_P)^H$ have degree less than
$[H:P]\le a$, since this permutation character contains $1_H$.
Hence $S\le\ker(1_P)^H\le P$. If $P=H$, the containment
$S\le P$ is immediate. Thus $S\le U$ in every inducing pair.

Let $\widehat\psi\in B_\pi(U)$ lift $\psi$.
Induction commutes with restriction to the $\pi$-elements, so
$(\widehat\psi^G)^0=\varphi$.
As $S$ is a $\pi$-group, this gives an equality of ordinary characters
\[
 (\widehat\psi^G)_S=\varphi_S=\chi_S.
\]
As $S\le U$ and $S\unlhd G$, Mackey's formula gives
\[
 \chi_S=(\widehat\psi^G)_S
        =\sum_{x\in U\backslash G}(\widehat\psi^x)_S.
\]
Thus every irreducible constituent of $\widehat\psi_S$ is a
constituent of $\chi_S$, and has degree $\theta(1)$ by
Clifford's theorem. If
$\widehat\psi_S=\sum_{\tau\in\Irr(S)}n_\tau\tau$, then
\[
 \psi(1)=\widehat\psi(1)
        =\theta(1)\sum_{\tau\in\Irr(S)}n_\tau.
\]
Therefore $\theta(1)\mid\psi(1)$ for every irreducible partial
inducer, giving the required divisibility.
If $\varphi$ is pseudo-monomial, then $\theta(1)=1$.
All constituents of $\chi_S$ are then linear, so
$S'\le\ker\chi$.
\end{proof}

\begin{proof}[Proof of Theorem A]
Let $S$ be a nontrivial derived term of $N$. If $H$ has odd order
or is a pseudo-$M$-group, Proposition~\ref{prop:hall-drop} gives
\[
 \E{S'}\subseteq\E{S}\setminus\{\min\E{S}\}.
\]
If $G$ is a pseudo-$M_\pi$-group, apply Lemma~\ref{lem:inducers}
to each canonical character attaining $\min\E{S}$ to obtain the
same inclusion. Every nontrivial term has a nonempty relative set.
The derived series therefore reaches $1$ in at most $|\E{N}|$ steps.
\end{proof}

\begin{example}\label{ex:fong}
We illustrate the use of canonical odd parts in
Corollary~\ref{cor:odd}(2) by considering an example in which
Berger's step of removing the least ordinary degree fails.
Let $N$ be extraspecial of order $27$ and exponent $3$.
Let $Q_8$ act faithfully on $N/N'$ and trivially on $N'$, and put
$G=N\rtimes Q_8$, as in the example following
\cite[Corollary~6.3]{IK}. The eight nonprincipal linear characters
of $N$ form one orbit. The two characters of degree three extend
to $G$ by coprime extension. Clifford theory and Gallagher's
theorem give
\[
 \cd(G\mid N)=\{3,6,8\},\qquad \cd(G\mid N')=\{3,6\}.
\]
Since $N$ is a normal Hall $2'$-subgroup, each orbit on $\Irr(N)$
gives one canonical character, with multiplicity one on restriction
\cite[Theorem~4.19]{Isaacs18}. Thus
$\Eodd{N}=\{1,3\}$ and $\Eodd{N'}=\{3\}$. On passing from $N$ to $N'$, the least ordinary degree $3$ survives.
The least canonical odd part $1$ disappears, as
Proposition~\ref{prop:hall-drop} predicts, and
$\dl(N)=|\Eodd{N}|=2$. In this example the odd parts of all
relative ordinary degrees give the same two sets.
\end{example}

\begin{example}\label{ex:sl23}
The hypothesis on the Hall $\pi$-subgroup in Theorem~A can hold
even when the hypothesis on the $\pi$-partial characters of $G$ fails.
In $G=\SL_2(3)$ take $\pi=\{2\}$ and $H=Q_8$, its normal Hall
$2$-subgroup. The unique nonlinear character of $H$ extends to a
canonical character of degree two \cite[Theorem~4.19]{Isaacs18}.
Its partial character has no proper inducer, because $G/G'\cong C_3$
and $G$ has no subgroup of index two. Thus $H$ is monomial,
although $G$ is not a pseudo-$M_\pi$-group. The three nonprincipal
linear characters of $H$ form one orbit, so
$\E{H}=\{1,2\}$ and $\E{H'}=\{2\}$.
\end{example}

The proof also gives a sufficient condition involving only the least
values. For every nonabelian derived term $S$ of $N$, it suffices
that $\chi^0$ is pseudo-monomial for each $\chi\in B_\pi(G\mid S)$
with $\chi(1)_\pi=\min\E{S}$.

We turn to the minimum $p$-parts.
For $p\in\pi$ and $S\unlhd G$, put
\[
 \Pp{S}=\{\chi(1)_p:\chi\in B_\pi(G\mid S)\}.
\]

\begin{samepage}
\begin{lemma}\label{lem:gcd}
Let $1\ne S\unlhd G$ be a $\pi$-subgroup and let $H$ be a Hall
$\pi$-subgroup of $G$. Then
\[
 \gcd\E{S}=\gcd\cd(H\mid S)=\bigl(\gcd\cd(G\mid S)\bigr)_\pi.
\]
In particular, for each $p\in\pi$,
\[
 \min_{\chi\in B_\pi(G\mid S)}\chi(1)_p
 =\min_{\chi\in\Irr(G\mid S)}\chi(1)_p .
\]
\end{lemma}
\end{samepage}
\begin{proof}
Put $m=\gcd\E{S}$. Lemma~\ref{lem:relative-fong}(ii) gives
$m\mid\beta(1)$ for each $\beta\in\Irr(H\mid S)$. Conversely,
every member of $\E{S}$ occurs as the degree of a Fong character
in $\Irr(H\mid S)$ by part~(i) and the definition of a Fong character.
This proves the first equality.

If $\psi\in\Irr(G\mid S)$, all constituents of $\psi_H$ belong to
$\Irr(H\mid S)$ by part~(i). Hence $m\mid\psi(1)$. Since $m$ is a $\pi$-number,
it divides the $\pi$-part of the gcd on the right. Conversely,
that $\pi$-part divides $\chi(1)_\pi$ for every
$\chi\in B_\pi(G\mid S)$. This proves the identity. Taking
$p$-parts gives the equality of minima.
\end{proof}

\begin{samepage}
\begin{proposition}\label{prop:pdrop}
If $1\ne S\unlhd G$ is a $\pi$-subgroup with an abelian normal
$p$-complement, where $p\in\pi$, then
\[
 \Pp{S'}\subseteq\Pp{S}\setminus\{\min\Pp{S}\}.
\]
\end{proposition}
\end{samepage}
\begin{proof}
By Lemma~\ref{lem:gcd}, every canonical character attaining the
least $p$-part also has least $p$-part among all ordinary irreducible
characters in $\Irr(G\mid S)$.
By \cite[Theorem~3.1]{IK}, we have $S'\le\ker\chi$ for each
such character.
Thus that value does not occur over $S'$.
\end{proof}

\begin{proof}[Proof of Theorem B]
Both assertions hold for $N=1$, so assume $N\ne1$.
For part~(1), let $C$ be an abelian normal $p$-complement of $N$.
For every derived term $S=N^{(i)}$, the subgroup $C\cap S$ is
an abelian normal $p$-complement of $S$, since
\[
 S/(C\cap S)\cong SC/C\le N/C.
\]
The same prime $p$ works at every step.
Proposition~\ref{prop:pdrop} and nonemptiness for nontrivial terms give
\[
 \dl(N)\le|\Pp{N}|\le|\E{N}|.
\]
For the second inequality, take $p$-parts of the members of $\E{N}$.

If $N$ is nilpotent, every Sylow subgroup $P$ is characteristic in $N$
and normal in $G$. For $P\in\Syl_p(N)$ its trivial normal
$p$-complement is abelian. Hence
$\dl(P)\le|\Pp{P}|\le|\E{N}|$.
Taking the maximum over the Sylow subgroups proves part~(2).
\end{proof}

\section{Fitting height and nilpotent residuals}\label{sec:residual}

Isaacs and Knutson proved that if $\chi(1)=\max \cd(G\mid N)$, with
$\chi\in\Irr(G\mid N)$, then $N\cap\ker\chi$ is nilpotent
\cite[Theorem~4.1]{IK}. We need a version for a canonical character
whose degree has the largest $\pi$-part. The first lemma describes
its values on $N$.

\begin{samepage}
\begin{lemma}\label{lem:canonical-core}
Let $G$ be $\pi$-separable, and let $1\ne N\unlhd G$ be a $\pi$-subgroup.
Choose $\chi\in B_\pi(G\mid N)$ such that
$b=\chi(1)_\pi=\max\E{N}$.
Suppose that $M\unlhd G$, $M\le N\cap\ker\chi$, and $G=MX$ for a
subgroup $X$. If $x\in N\cap X$ and $\chi(x)\ne0$, then
$x\in\core_G(X)=\bigcap_{g\in G}X^g$.
\end{lemma}
\end{samepage}

\begin{proof}
Write $\varphi=\chi^0$, $\psi=\varphi_X$ and $A=N\cap X$.
Since $M\le\ker\chi$, $\chi$ is inflated from $B_\pi(G/M)$.
The isomorphism $X/(M\cap X)\cong G/M$ and Lewis's inflation theorem
give $\chi_X\in B_\pi(X)$, so $\psi\in I_\pi(X)$.
By Clifford's theorem, $\chi_N$ has no principal constituent.
As $N=MA$ and $M\le\ker\chi$, the same holds for $\psi_A=\chi_A$. Mackey's formula gives
$(\psi^G)_N=(\psi_A)^N$. By Frobenius reciprocity this character
also has no principal constituent. Hence the canonical lift of each
irreducible partial constituent $\eta$ of $\psi^G$ belongs to
$B_\pi(G\mid N)$, and $\eta(1)_\pi\le b$.

Let $H$ be a Hall $\pi$-subgroup of $G$ and put $U=H\cap X$.
Since $M\le N\le H$, we have $G=HX$ and $U$ is a Hall
$\pi$-subgroup of $X$. Choose a Fong character $\alpha\in\Irr(H)$
for $\eta$. Since $(\psi^G)_H=(\psi_U)^H$, the restrictions
$\alpha_U$ and $\psi_U$ have a common irreducible constituent
$\beta$. Every constituent of $\psi_U$ has degree at least
$\psi(1)_\pi=b$. It follows that
\[
 b\le\beta(1)\le\alpha(1)=\eta(1)_\pi\le b.
\]
In particular, $\alpha_U=\beta$ and Mackey's formula gives
$(\alpha^G)_X=\beta^X$.

We claim that $\eta(x)/\eta(1)=\psi(x)/\psi(1)$ for $x\in A$.
The constituents of $\eta_N$ form a single $G$-orbit, and every
constituent of $\alpha_N$ belongs to it. Thus $(\alpha^G)_N$ and
$\eta_N$ are positive multiples of the same orbit sum.
Likewise, $(\beta^X)_A$ and $\psi_A$ are multiples of the same
$X$-orbit sum, since $A\unlhd X$ and $\beta$ occurs in $\psi_U$.
Since $(\alpha^G)_A=(\beta^X)_A$, the two normalized
restrictions agree on $A$, as claimed.

Summing the claim over the constituents of $\psi^G$ with their
multiplicities gives
\[
 \psi^G(x)=[G:X]\psi(x)\qquad(x\in A).
\]
The induction formula also gives $\psi^G(x)=f(x)\psi(x)$, where
$f(x)$ is the number of cosets of $X$ fixed by $x$. Indeed,
$\psi$ is the restriction of the class function $\varphi$, so all
fixed cosets give the same value. If $\chi(x)=\psi(x)\ne0$,
then $f(x)=[G:X]$. This means that $x\in\core_G(X)$.
\end{proof}

\begin{samepage}
\begin{proposition}\label{prop:max-kernel}
With $G,N,\chi$ as in Lemma~\ref{lem:canonical-core}, the group
$K=N\cap\ker\chi$ is nilpotent. Moreover, if $B\le K$ and $A/B$
is an abelian chief factor of $G$ with $A\le N$, then $A$ is
nilpotent.
\end{proposition}
\end{samepage}

\begin{proof}
If $K$ is not nilpotent, choose a nonnormal Sylow subgroup $P$
of $K$ and put $X=N_G(P)$. By the Frattini argument $G=KX$.
Every element of $K\cap X$ has character value $\chi(1)$, so
Lemma~\ref{lem:canonical-core} gives $K\cap X=K\cap\core_G(X)\unlhd G$.
But $P$ is the unique Sylow subgroup for its prime in
$K\cap X=N_K(P)$. It follows that $P\unlhd G$, a contradiction.

Now $B$ is nilpotent. Suppose $A$ has a nonnormal Sylow
$q$-subgroup $P$. Then $q$ is the prime dividing $|A/B|$.
For any other prime, the corresponding Sylow subgroup of $A$ is
the unique Sylow subgroup of $B$ for that prime and is normal in $A$.
Thus $A=BP$. Put $X=N_G(P)$, $C=\core_G(X)$, and $Y=A\cap X$.
The Frattini argument gives $G=BX$, and Lemma~\ref{lem:canonical-core} gives
$B\cap X\le C$. Also $Y/(B\cap X)\cong A/B$ is a chief factor
for $X$. Hence $Y\cap C$ equals $Y$ or $B\cap X$.
In the second case $Y\le N\cap X$, so the lemma makes $\chi$
vanish on $Y\setminus(B\cap X)$. It equals $\chi(1)$ on $B\cap X$.
In particular $[\chi_Y,1_Y]>0$.
Since $\chi_X$ is irreducible by $G=BX$ and $B\le\ker\chi$,
and $Y\unlhd X$, Clifford's theorem gives $Y\le\ker\chi$.
The lemma now gives $Y\le C$ in this case as well.
Thus $Y=A\cap C\unlhd G$, and $P$ is the unique Sylow
$q$-subgroup of $Y=N_A(P)$. This again gives $P\unlhd G$,
a contradiction.
\end{proof}

The nilpotent residual $N^\infty$ satisfies $[N^\infty,N]=N^\infty$.
For $K\unlhd N$ we have $(N/K)^\infty=N^\infty K/K$, as can be
seen by taking the image of the lower central series. We use this
identity and the following consequence of Proposition~\ref{prop:max-kernel}.
Compare the ordinary result in \cite[Lemma~4.6]{IK}.

\begin{samepage}
\begin{lemma}\label{lem:max-residual}
Let $G$ be $\pi$-separable, let $1\ne N\unlhd G$ be a $\pi$-subgroup,
and let $M\unlhd G$ with $M\le N$. Suppose that $\F(M)$ is a
$p$-group. If $b=\max\E{N}$ belongs to
$\mathcal E_\pi(G/M^\infty\mid N/M^\infty)$, then $M$ is a $p$-group.
\end{lemma}
\end{samepage}
\begin{proof}
Inflate a canonical character of $G/M^\infty$ attaining $b$ to
$\chi\in B_\pi(G\mid N)$, and put $K=M\cap\ker\chi$.
Proposition~\ref{prop:max-kernel} makes $N\cap\ker\chi$ nilpotent.
Thus $K$ is a nilpotent normal subgroup of $M$, so $K\le\F(M)$
is a $p$-group. Since $M^\infty\le K$, the quotient $M/K$ is nilpotent.

If a prime $q\ne p$ divides $|M/K|$, its Sylow $q$-subgroup is
characteristic in $M/K$ and contains a minimal normal subgroup $Y/K$
of $G/K$. Then $Y/K$ is an abelian chief factor of $G$ with $Y\le N$.
As $K\le N\cap\ker\chi$, Proposition~\ref{prop:max-kernel} makes $Y$
nilpotent. It follows that $Y\le\F(M)$, contrary to $q\mid |Y|$.
Hence $M/K$, and therefore $M$, is a $p$-group.
\end{proof}

\begin{samepage}
\begin{lemma}\label{lem:fitting-transfer}
Let $G$ be $\pi$-separable and let $1\ne N\unlhd G$ be a solvable
$\pi$-subgroup. If $F=\F(N)$, then
\begin{equation}\label{eq:fitting-maximum}
 \mathcal E_\pi(G/F\mid N/F)
 \subseteq \E{N}\setminus\{\max\E{N}\}.
\end{equation}
\end{lemma}
\end{samepage}
\begin{proof}
Inflation gives the inclusion in $\E{N}$. If the largest value also
occurred in the quotient, it would be attained by a canonical
character $\chi\in B_\pi(G\mid N)$ with $F\le\ker\chi$.
By Proposition~\ref{prop:max-kernel}, $N\cap\ker\chi$ is nilpotent,
so it equals $F$. Since $N\nleq\ker\chi$, we have $F<N$. Choose a
minimal normal subgroup $Y/F$ of $G/F$ contained in $N/F$. It is
abelian because $N$ is solvable. The second assertion of the same
proposition makes $Y$ nilpotent. This contradicts $F<Y\unlhd N$.
\end{proof}

\begin{proof}[Proof of Theorem C]
For $N=1$ the assertions are immediate. Otherwise $\F(N)\ne1$.
Induction on $|N|$ and Lemma~\ref{lem:fitting-transfer} give
\[
 h(N)=1+h(N/\F(N))
 \le1+|\mathcal E_\pi(G/\F(N)\mid N/\F(N))|\le|\E{N}|.
\]
If all Sylow subgroups of $N$ are abelian, every nilpotent section
of $N$ is abelian. Thus the upper Fitting series is an abelian series,
so $\dl(N)\le h(N)$.

We next prove the derived-length bound when $R=N^\infty$ is abelian.
Suppose the bound is false, and choose a counterexample with $|G|$ least. Put
$n=|\E{N}|$. Theorem~B(2) proves the bound for nilpotent $N$, so
$N$ is not nilpotent and $R\ne1$.
Let $1\ne K\unlhd G$. The image of $N$ in $G/K$ has abelian
nilpotent residual $RK/K$. By our choice of $G$ and
\eqref{eq:canonical-inflation},
\[
 \dl(NK/K)\le|\mathcal E_\pi(G/K\mid NK/K)|\le n.
\]
If a minimal normal subgroup $L$ of $G$ were not contained in $N$,
then $L\cap N=1$ and the preceding bound would apply to
$NL/L\cong N$. Thus every such $L$ lies in $N$. Since $N$ is
solvable, $L$ is elementary abelian. In particular,
\[
 n<\dl(N)\le1+\dl(N/L)\le n+1.
\]
It follows that $1\ne N^{(n)}\le L$. As $N^{(n)}$ is normal
in $G$, every minimal normal subgroup of $G$ equals $N^{(n)}$.
Let $p$ be the prime dividing its order. Each Sylow subgroup of
$\F(N)$ is normal in $G$, so $\F(N)$ is a $p$-group.

Now $N$ is not a $p$-group. Lemma~\ref{lem:max-residual}, with
$M=N$, shows that $\max\E{N}$ does not occur in
$\mathcal E_\pi(G/R\mid N/R)$. Since $N/R$ is nilpotent,
Theorem~B(2) gives
\[
 \dl(N/R)\le|\mathcal E_\pi(G/R\mid N/R)|\le n-1.
\]
As $R$ is abelian, $\dl(N)\le1+\dl(N/R)\le n$, a contradiction.

Finally take arbitrary $R=N^\infty$. If $R=1$, use Theorem~B(2).
If $R\ne1$, the residual of $N/R'$ is the abelian group $R/R'$.
Applying the case just proved in $G/R'$ and using inflation, we get
\[
 \dl(N)\le\dl(R')+\dl(N/R')\le\dl(R)-1+|\E{N}|.
\]
This gives the stated formula in both cases.
\end{proof}

Lemma~\ref{lem:fitting-transfer} also bounds the derived length
in terms of the Fitting quotient. Suppose that $N\ne1$, put $F=\F(N)$, and assume that
Conjecture~\ref{conj:canonical} holds for $N/F$ in $G/F$. Then
\begin{equation}\label{eq:fitting-derived}
 \dl(N)\le\dl(F)+\dl(N/F)\le|\E{N}|+\dl(F)-1.
\end{equation}
An abelian $F$ therefore suffices to pass the conjecture from $N/F$ to $N$.

\begin{samepage}
\begin{corollary}\label{cor:fitting-factors}
Let $G$ be $\pi$-separable and let $N\unlhd G$ be a solvable
$\pi$-subgroup. If every upper Fitting factor of $N$ below the top
factor is abelian, then $\dl(N)\le|\E{N}|$.
\end{corollary}
\end{samepage}
\begin{proof}
For nilpotent $N$, use Theorem~B(2). Otherwise $\F(N)$ is abelian,
and $N/\F(N)$ has the same hypothesis with one fewer Fitting
factor. Induction and \eqref{eq:fitting-derived} give the result.
\end{proof}

For example, let $G=N=S_4$ and $\pi=\{2,3\}$.
The upper Fitting series is $1<V_4<A_4<S_4$.
Here $\E{N}=\{1,2,3\}$ and $N^\infty=A_4$.
The residual bound in Theorem~C gives $4$, while
Corollary~\ref{cor:fitting-factors} gives $\dl(S_4)\le3$,
which is an equality.

\begin{samepage}
\begin{corollary}\label{cor:one-value}
Let $G$ be $\pi$-separable and let $N\unlhd G$ be a solvable
$\pi$-subgroup. If $|\E{N}|\le1$, then $N$ is abelian.
\end{corollary}
\end{samepage}
\begin{proof}
By Theorem~C, $h(N)\le1$, so $N$ is nilpotent.
Theorem~B(2) gives $\dl(N)\le1$.
\end{proof}

Combining this case with Isaacs's minimum-degree theorem gives
a canonical version of his linear bound.

\begin{samepage}
\begin{corollary}\label{cor:linear}
Let $G$ be $\pi$-separable and suppose that a Hall $\pi$-subgroup
of $G$ is solvable. If $1\ne N\unlhd G$ is a $\pi$-subgroup and
$m=|\E{N}|$, then $\dl(N)\le3m-2$.
\end{corollary}
\end{samepage}
\begin{proof}
Let $H$ be a solvable Hall $\pi$-subgroup and let $1\ne S\unlhd G$
be a $\pi$-subgroup. Choose $\chi\in B_\pi(G\mid S)$ with
$\chi(1)_\pi=\min\E{S}$.
By Lemma~\ref{lem:relative-fong}(iii), a Fong constituent $\alpha$ of
$\chi_H$ has the least degree in $\Irr(H\mid S)$.
Isaacs's theorem \cite[Theorem~6(a)]{Isaacs75} gives
$S'''\le\ker\alpha$. Lemma~\ref{lem:relative-fong}(i) then gives
$S'''\le\ker\chi$. This holds for every $\chi$ attaining the
least $\pi$-part, so
\[
 \E{S'''}\subseteq\E{S}\setminus\{\min\E{S}\}.
\]
We now use induction on $m$. The case $m=1$ is
Corollary~\ref{cor:one-value}. For $m\ge2$, the result is immediate
if $N'''=1$. Otherwise $|\E{N'''}|\le m-1$, and induction gives
\[
 \dl(N)\le3+\dl(N''')\le3+3(m-1)-2=3m-2.
\]
\end{proof}

For a $p$-solvable group, the canonical lifting bijection gives
the following Brauer formulation of Theorem~C.

\begin{samepage}
\begin{corollary}\label{cor:brauer-residual}
Let $G$ be $p$-solvable and let $N\unlhd G$ be a solvable
$p'$-subgroup. Then
\[
 h(N)\le e_p(G\mid N),\qquad
 \dl(N)\le e_p(G\mid N)+\max\{\dl(N^\infty)-1,0\}.
\]
In particular, $\dl(N)\le e_p(G\mid N)$ if $N$ is
abelian-by-nilpotent or every Sylow subgroup of $N$ is abelian.
\end{corollary}
\end{samepage}
\begin{proof}
Take $\pi=p'$ in Theorem~C and use
$e_p(G\mid N)=|\mathcal E_{p'}(G\mid N)|$.
\end{proof}

Taking $\pi$ to be the set of all primes gives ordinary relative
bounds in an arbitrary group $G$.

\begin{samepage}
\begin{corollary}\label{cor:ordinary-intro}
Let $N\unlhd G$ be solvable. Then
\[
 \dl(N)\le|\cd(G\mid N)|+\max\{\dl(N^\infty)-1,0\}.
\]
In particular, the relative inequality holds if $N$ is
abelian-by-nilpotent. The ordinary Isaacs--Seitz inequality holds
for every solvable group $G$ whose derived subgroup is
abelian-by-nilpotent.
\end{corollary}
\end{samepage}
\begin{proof}
The first two assertions follow from Theorem~C with $\pi$ the
set of all primes. For the last assertion, the case $G=1$ is
immediate. Otherwise apply the relative bound to $G'$ to obtain
\[
 \dl(G)=1+\dl(G')\le1+|\cd(G\mid G')|=|\cd(G)|.\qedhere
\]
\end{proof}

The odd-order result gives a further ordinary case.

\begin{samepage}
\begin{corollary}\label{cor:normal-two}
Let $G$ be solvable and let $N\unlhd G$. If a Sylow $2$-subgroup
of $N$ is normal and abelian, then $\dl(N)\le|\cd(G\mid N)|$.
\end{corollary}
\end{samepage}
\begin{proof}
Suppose the assertion is false and choose a counterexample with
$|G|$ least. Put $n=|\cd(G\mid N)|$ and let $S$ be the normal
abelian Sylow $2$-subgroup of $N$.
By Corollary~\ref{cor:odd}(2), $S\ne1$.
For every $1\ne K\unlhd G$, the image of $S$ is a normal abelian
Sylow $2$-subgroup of the image of $N$. Our choice of $G$ and
inflation therefore give
\[
 \dl(NK/K)\le|\cd(G/K\mid NK/K)|\le n.
\]
If $L$ is a minimal normal subgroup of $G$ and $L\nleq N$,
then $L\cap N=1$, and the preceding inequality applies to
$NL/L\cong N$, a contradiction. Thus $L\le N$.
Since $G$ is solvable, $L$ is elementary abelian, and
\[
 n<\dl(N)\le1+\dl(N/L)\le n+1.
\]
Hence $1\ne N^{(n)}\le L$. This holds for every minimal normal
subgroup of $G$, so $L=N^{(n)}$ is the unique one.
The subgroup $S$ is characteristic in $N$ and normal in $G$,
so $L\le S$. Thus $L$ is a $2$-group.
Every Sylow subgroup of $\F(N)$ is normal in $G$, and uniqueness
of $L$ forces $\F(N)$ to be a $2$-group. Since $S$ is a normal
Sylow $2$-subgroup of $N$, it follows that $\F(N)=S$.
By Lemma~\ref{lem:fitting-transfer}, with $\pi$ the set of all primes,
\[
 |\cd(G/S\mid N/S)|\le n-1.
\]
Now $N/S$ has odd order, so Corollary~\ref{cor:odd}(2) gives
\[
 \dl(N)\le1+\dl(N/S)\le1+|\cd(G/S\mid N/S)|\le n,
\]
the required contradiction.
\end{proof}

\section{Brauer characters of arbitrary finite groups}\label{sec:brauer}

Let $G$ be a finite group and fix a prime $p$. We write
$\IBr(G)=\IBr_p(G)$ and $\IBr(G\mid S)=\IBr_p(G\mid S)$.
Throughout, $q$ denotes a prime different from $p$.
If $G$ is $p$-solvable, Sections~\ref{sec:canonical}
and~\ref{sec:residual} apply with $\pi=p'$. For arbitrary $G$ we
use ordinary characters on a normal $p'$-subgroup $S$.

We record two facts about restriction to $S$. First, if
$\xi\in\IBr(G)$ or $\xi\in\Irr(G)$ lies over $\theta\in\Irr(S)$,
Clifford's theorem gives
\begin{equation}\label{eq:brauer-clifford}
 \xi_S=e\sum_{\tau\in\mathcal O}\tau,\qquad
 \xi(1)=e[G:G_\theta]\theta(1)
\end{equation}
where $e$ is a positive integer and $\mathcal O$ and $G_\theta$ are the
orbit and stabilizer of $\theta$ in $G$. Every $\theta$ occurs in both
characteristics.
For the modular statements see \cite[Corollary~8.7]{Navarro98}.
In particular, $\IBr(G\mid S)$ is nonempty if $S\ne1$, and its
members have no principal constituent on $S$.

Second, for $S\ne1$ the ordinary and Brauer relative degrees satisfy
\begin{equation}\label{eq:brauer-gcd}
 \gcd\{\varphi(1):\varphi\in\IBr(G\mid S)\}
       =\gcd\cd(G\mid S).
\end{equation}
To see this, write $\chi^0=\chi|_{G_{p'}}$. If
$\chi\in\Irr(G\mid S)$, then all constituents of $\chi^0$ lie in
$\IBr(G\mid S)$, since $(\chi^0)_S=\chi_S$ has no principal
constituent. If $S\le\ker\chi$, all constituents have kernels
containing $S$. By \cite[Corollary~2.16]{Navarro98}, every
$\varphi\in\IBr(G\mid S)$ is an integral linear combination of
restrictions $\chi^0$. Project this equality onto the span of
$\IBr(G\mid S)$ in the basis $\IBr(G)$. The terms from
$\Irr(G\mid S)$ are retained in full, and the others disappear.
Evaluation at $1$ now gives both divisibilities in \eqref{eq:brauer-gcd}.
In particular, the least prime-power parts of the two sets of
degrees agree, prime by prime. We next identify these minima.

\begin{lemma}\label{lem:brauer-min}
Let $1\ne S\unlhd G$ be a $p'$-subgroup. For $Q\in\Syl_q(G)$ put
$X=SQ$. Then
\[
 \min_{\varphi\in\IBr(G\mid S)}\varphi(1)_q
 =\min_{\eta\in\Irr(X\mid S)}\eta(1)_q
 =\min_{\chi\in\Irr(G\mid S)}\chi(1)_q.
\]
If $\varphi$ attains the first minimum, some constituent of
$\varphi_X$ attains the middle one.
\end{lemma}
\begin{proof}
The outer minima agree by \eqref{eq:brauer-gcd}. Write $u$ for the
middle minimum. The order of $X$ is prime to $p$, so $\varphi_X$ is
an ordinary character. If $\varphi\in\IBr(G\mid S)$, each constituent
of $\varphi_X$ belongs to $\Irr(X\mid S)$ by restriction to $S$.
Its degree is divisible by $u$, since its $q$-part is a power of
$q$ at least $u$. Thus $u\mid\varphi(1)$.

Conversely, choose $\eta\in\Irr(X\mid S)$ with $\eta(1)_q=u$.
The restriction of $\eta^G$ to $S$ is a sum of $G$-conjugates
of $\eta_S$, so every constituent of $\eta^G$ lies in
$\Irr(G\mid S)$. The degree $[G:X]\eta(1)$ has $q$-part $u$.
If every constituent had larger $q$-part, then $qu$ would divide
this degree. This proves equality. The same divisibility argument
applied to $\varphi_X$ proves the last assertion.
\end{proof}

\begin{lemma}\label{lem:brauer-ppart}
Let $1\ne S\unlhd G$ be a $p'$-subgroup and let $P\in\Syl_p(G)$.
Then
\[
 \min_{\varphi\in\IBr(G\mid S)}\varphi(1)_p
 =\min_{\chi\in\Irr(G\mid S)}\chi(1)_p
 =\min_{1_S\ne\theta\in\Irr(S)}[G:G_\theta]_p .
\]
This value is one if and only if $C_S(P)\ne1$.
\end{lemma}
\begin{proof}
Denote the last minimum by $m$. By \eqref{eq:brauer-clifford},
$m$ divides every relative Brauer degree over $S$. Choose a
nonprincipal $\theta$ with $[G:G_\theta]_p=m$ and take
$U\in\Syl_p(G_\theta)$. The character $\theta$ is invariant in
$SU$, and $SU/S$ is a $p$-group. Green's theorem
\cite[Theorem~8.11]{Navarro98} gives an extension
$\nu\in\IBr(SU)$ of $\theta$. Its induction to $G$ has degree
$[G:SU]\theta(1)$, with $p$-part $m$, since $\theta(1)\mid |S|$. The restriction of $\nu^G$ to $S$ is a sum of conjugates
of $\theta$. Hence its irreducible constituents all lie over $S$,
and at least one has degree with $p$-part $m$. This proves the
formula for Brauer characters. Equation~\eqref{eq:brauer-gcd}
gives the ordinary formula as well.

Finally, $m=1$ precisely when a conjugate of $P$ fixes a
nonprincipal character of $S$, or equivalently when $P$ fixes one.
By the Glauberman correspondence for the coprime action of $P$
on $S$, the number of $P$-invariant irreducible characters of $S$
is $|\Irr(C_S(P))|$ \cite[Theorem~13.1]{Isaacs76}. Since $1_S$ is
always invariant, the assertion follows.
\end{proof}

Thompson's character degree theorem gives a normal $q$-complement
when $q$ divides every nonlinear ordinary irreducible degree
\cite[Corollary~12.2]{Isaacs76}. Berkovich \cite{Berkovich} and
Isaacs and Knutson \cite[Theorem~D]{IK} obtained ordinary relative
versions. Over a normal $p'$-subgroup these give the following
Brauer result.

\Needspace{13\baselineskip}
\begin{theorem}\label{thm:brauer-thompson}
Let $N\unlhd G$ be a $p'$-subgroup and let $P\in\Syl_p(G)$.
\begin{enumerate}
\item If $q$ divides $\varphi(1)$ for every
$\varphi\in\IBr(G\mid N')$, then $N$ has a normal $q$-complement
and is solvable.
\item We have
\[
 \begin{aligned}
 C_N(P)=1
 &\ \Longleftrightarrow\ p\mid\varphi(1)
      \quad\text{for all }\varphi\in\IBr(G\mid N)\\
 &\ \Longleftrightarrow\ p\mid d
      \quad\text{for all }d\in\cd(G\mid N).
 \end{aligned}
\]
Under these conditions $N$ is solvable. If, in addition, the image
of $P$ in $\operatorname{Aut}(N)$ has order at most $p$, then $N$
is nilpotent. In particular this holds if $|G|_p=p$.
\end{enumerate}
\end{theorem}
\begin{proof}
For (1), an abelian $N$ has a characteristic $q$-complement.
If $N'\ne1$, equation~\eqref{eq:brauer-gcd} for $S=N'$ shows that
$q$ divides every member of $\cd(G\mid N')$. The elementary part
of Isaacs and Knutson's argument \cite[Theorem~2.1]{IK} gives the
normal $q$-complement. Their Theorem~D gives solvability.

For (2), the assertions are immediate if $N=1$. Otherwise the
equivalences follow from Lemma~\ref{lem:brauer-ppart}. The action
of $P$ on $N$ is coprime, so $C_N(P)=1$ implies solvability by
\cite[Lemma~2.2]{IK}. This solvability result, like the one in (1),
uses the classification of finite simple groups. If the image of
$P$ has order at most $p$, it now has order exactly $p$, since
$N\ne1$. A generator acts without nontrivial fixed points on $N$.
Thompson's theorem on automorphisms of prime order
\cite{Thompson59} gives nilpotence.
\end{proof}

A linear Brauer character has $G'$ in its kernel. Thus (1) also
applies if $q$ divides the degree of every nonlinear member of
$\IBr(G\mid N)$. For the nonlinear Brauer characters of the whole
group, Gow and Humphreys proved a normal $q$-complement theorem for
$p$-solvable $G$ \cite{GowHumphreys}. Navarro and Tiep obtained
one for arbitrary $G$ when $q$ is odd and $(p,q)\ne(2,3)$
\cite[Theorem~A]{NavarroTiep}. In characteristic $p$, Navarro and
Wolf showed that for $p$-solvable $G$ all nonlinear $p$-Brauer
degrees are divisible by $p$ if and only if $G'\cap N_G(P)\le P$
\cite[Theorem~A]{NavarroWolf}.

We next consider the opposite divisibility condition. The
It\^o--Michler theorem characterizes normal abelian Sylow subgroups
by ordinary character degrees \cite{Ito,Michler}. Michler's modular
theorem says that $P\unlhd G$ precisely when all irreducible
$p$-Brauer degrees of $G$ are prime to $p$ \cite[p.~39]{Navarro98}.

\Needspace{10\baselineskip}
\begin{proposition}\label{prop:brauer-ito}
Let $N\unlhd G$ be a $p'$-subgroup and let $P\in\Syl_p(G)$.
\begin{enumerate}
\item If $q$ divides no degree in $\IBr(G\mid N)$, then $N$ has
a normal abelian Sylow $q$-subgroup.
\item Suppose that $G/N$ has a normal Sylow $p$-subgroup. Then
\[
 \begin{aligned}
 p\nmid\varphi(1)\text{ for every }\varphi\in\IBr(G\mid N)
 &\quad\Longleftrightarrow\quad [N,P]=1\\
 &\quad\Longleftrightarrow\quad P\unlhd G.
 \end{aligned}
\]
\end{enumerate}
\end{proposition}
\begin{proof}
For (1), every nonprincipal $\theta\in\Irr(N)$ lies under a member
of $\IBr(G\mid N)$ whose degree is divisible by $\theta(1)$, by
\eqref{eq:brauer-clifford}. Thus $q$ divides no member of $\cd(N)$.
Apply the It\^o--Michler theorem to $N$.

For (2), $NP$ is normal in $G$. Suppose first that all relative
Brauer degrees over $N$ are prime to $p$. For each
$\theta\in\Irr(N)$ the index $[G:G_\theta]$ is prime to $p$, again
by \eqref{eq:brauer-clifford}. Thus some Sylow $p$-subgroup of $G$
fixes $\theta$. Every such subgroup is contained in $NP$ and is
conjugate to $P$ by an element of $N$. Since inner automorphisms of
$N$ fix $\theta$, $P$ fixes $\theta$ as well.

Now each $x\in P$ fixes every conjugacy class of $N$, by Brauer's
permutation lemma \cite[Theorem~6.32]{Isaacs76}. Each class has
size prime to $p$, so $\langle x\rangle$ fixes an element in each
class. Hence $C_N(x)$ meets every conjugacy class of $N$. The
conjugates of a proper subgroup cannot cover a finite group, so
$C_N(x)=N$. This proves $[N,P]=1$. It follows that $NP=N\times P$.
Its unique Sylow $p$-subgroup $P$ is characteristic in $NP$, hence
normal in $G$. Finally, if $P\unlhd G$, then $P$ is in the kernel
of every irreducible $p$-Brauer character by
\cite[Lemma~2.32]{Navarro98}. These characters all come from the
$p'$-group $G/P$, so their degrees are prime to $p$.
\end{proof}

Thus the step from $G/N$ to $G$ in Michler's modular theorem
requires only Clifford theory and coprime action once the quotient
has a normal Sylow $p$-subgroup. In characteristic two, the Brauer degrees of $A_5$
are $1,2,2,4$ \cite[p.~372]{NavarroWolf}, although its Sylow $3$-
and $5$-subgroups are not normal. Also, for $G=C_3\times A_5$,
$N=C_3$ and $p=2$, we have $[N,P]=1$, but $\IBr(G\mid N)$
contains a character of degree two. Take the product of a
nonprincipal character of $C_3$ with a degree-two Brauer character
of $A_5$ \cite[Theorem~8.21]{Navarro98}. The converse implication
can fail even for solvable $G$, as follows.

\begin{example}\label{ex:affine-brauer}
Let $V=(\mathbb F_8,+)$, let $P=\langle x\mapsto x^2\rangle$, and
put $G=V\rtimes(\mathbb F_8^\times\rtimes P)=\mathrm{A}\Gamma\mathrm L_1(8)$.
Take $N=V$ and $p=3$.
The seven nonprincipal characters of $V$ form one orbit under
$\mathbb F_8^\times$. The character
$\lambda(v)=(-1)^{\operatorname{Tr}_{\mathbb F_8/\mathbb F_2}(v)}$
is fixed by $P$, so its inertia group is $V\rtimes P$. By Green's
theorem, $\lambda$ has a unique irreducible Brauer character above
it in this inertia group, and this character extends $\lambda$.
The Clifford correspondence now gives exactly one member of
$\IBr_3(G\mid V)$, of degree $7$
\cite[Theorems~8.9 and~8.11]{Navarro98}. Here $G/V\cong C_7\rtimes C_3$ has seven Sylow $3$-subgroups and
$C_V(P)=(\mathbb F_2,+)<V$. Thus relative degrees prime to $p$
can occur with $[N,P]\ne1$.
\end{example}

We turn to derived length. The following proposition transfers
the minimum-$q$-part theorem of Isaacs and Knutson to Brauer
characters in arbitrary finite groups.

\begin{proposition}\label{prop:brauer-complement}
Let $N\unlhd G$ be a $p'$-subgroup with an abelian normal
$q$-complement. If $\varphi\in\IBr(G\mid N)$ has least possible
$q$-part of its degree, then $N'\le\ker\varphi$.
\end{proposition}
\begin{proof}
Take $Q\in\Syl_q(G)$ and put $X=NQ$. By
Lemma~\ref{lem:brauer-min}, some constituent $\eta$ of $\varphi_X$
attains the least $q$-part in $\Irr(X\mid N)$. Applying
\cite[Theorem~3.1]{IK} to $N\unlhd X$ gives $N'\le\ker\eta$.
Thus the restriction of $\varphi$ to $N'$ has a principal
constituent. As $N'\unlhd G$, Clifford's theorem gives
$N'\le\ker\varphi$.
\end{proof}

\Needspace{10\baselineskip}
\begin{theorem}\label{thm:brauer-taketa}
Let $N\unlhd G$ be a $p'$-subgroup.
\begin{enumerate}
\item If $N$ has an abelian normal $q$-complement, then
\[
 \dl(N)\le
 \bigl|\{\varphi(1)_q:\varphi\in\IBr(G\mid N)\}\bigr|
 \le e_p(G\mid N).
\]
\item If $N$ is nilpotent, then $\dl(N)\le e_p(G\mid N)$.
\item If $e_p(G\mid N)\le1$, then $N$ is abelian.
\end{enumerate}
\end{theorem}
\begin{proof}
For (1), let $C$ be the given complement. Each nontrivial term
$S=N^{(i)}$ has the abelian normal $q$-complement $S\cap C$,
since $S/(S\cap C)$ embeds in $N/C$. By
Proposition~\ref{prop:brauer-complement}, the least $q$-part
occurring over $S$ is absent over $S'$. Also,
$\IBr(G\mid S')\subseteq\IBr(G\mid S)$, and the latter set is
nonempty. Thus the number of distinct $q$-parts drops by at least
one at every nontrivial derived step. This gives the first
inequality. The second follows from $(d_{p'})_q=d_q$.

For (2), we may assume that $N\ne1$. Each Sylow $q$-subgroup $Q$
of $N$ is characteristic in $N$ and therefore normal in $G$.
Its trivial $q$-complement is abelian, so (1) gives
$\dl(Q)\le e_p(G\mid Q)\le e_p(G\mid N)$.
The maximum of these derived lengths is $\dl(N)$.

For (3), argue by induction on $|N|$. If $N$ is nonabelian,
choose a nonlinear $\theta\in\Irr(N)$ and a prime $q$ dividing
$\theta(1)$. Then $q\mid |N|$ and $q\ne p$. By
\eqref{eq:brauer-clifford}, $q$ divides the degree of some
$\varphi\in\IBr(G\mid N)$. There is only one $p'$-part over $N$,
so $q$ divides every relative Brauer degree over $N$ and hence
every one over $N'$. The elementary normal-complement conclusion
of Theorem~\ref{thm:brauer-thompson}(1) gives a normal
$q$-complement $C$ in $N$. It is characteristic in $N$ and
proper since $q\mid |N|$. Now $e_p(G\mid C)\le1$, so induction
makes $C$ abelian. Part~(1) gives $\dl(N)\le1$, a contradiction.
\end{proof}

The proof of (3) uses neither solvability of $N$ nor the
classification of finite simple groups. If a normal $p'$-subgroup
has an abelian normal $p$-complement, it is itself abelian.

\begin{corollary}\label{cor:brauer-cases}
Let $N\unlhd G$ be a $p'$-subgroup. The bound
$\dl(N)\le e_p(G\mid N)$ holds if $N$ is solvable of derived
length at most two. It also holds if $|G|_p=p$ and $p$ divides
every degree in $\IBr(G\mid N)$.
\end{corollary}
\begin{proof}
A nontrivial abelian $N$ has $e_p(G\mid N)\ge1$. If $N$ is
nonabelian, Theorem~\ref{thm:brauer-taketa}(3) gives
$e_p(G\mid N)\ge2$. This proves the first assertion, including
the trivial case. In the second case
Theorem~\ref{thm:brauer-thompson}(2) gives nilpotence, so
Theorem~\ref{thm:brauer-taketa}(2) applies.
\end{proof}

\section*{Acknowledgments}

This work was made possible with the support of a research scholarship
from the German Academic Exchange Service (DAAD).
The author also thanks RPTU Kaiserslautern--Landau for its hospitality
during his research stay at the Department of Mathematics.

\end{document}